\documentclass{article}
\usepackage{tikz}
\usepackage{tikz-cd}
\usepackage{pgfplots}
\pgfplotsset{compat=1.18}
\usepackage{relsize}
\usepackage{amsfonts}
\usepackage{amsthm}
\usepackage{amsmath}
\usepackage{amssymb}
\usepackage{cite}
\usepackage{mathtools} 
\usepackage{authblk} 
\usepackage{xcolor}
\usepackage{soul} 
\usepackage{graphicx} 
\usepackage{nccmath} 
\usepackage[shortlabels]{enumitem}

\usepackage[top=1in, bottom=1in, left=1in, right=1in]{geometry}

\newtheorem{prop}{Proposition}[section]
\newtheorem{thm}{Theorem}[section]

\theoremstyle{definition}
\newtheorem{defn}{Definition}[section]

\theoremstyle{remark}
\newtheorem{remark}{Remark}[section]

\DeclareMathOperator*{\re}{Re}
\DeclareMathOperator*{\erf}{erf}

\definecolor{cucol}{rgb}{0,0,0.8}
\definecolor{afcol}{rgb}{1,0,0}

\begin{document}


\title{Variable-Order Hadamard Fractional Calculus\\
    Via the Truncated Mellin Transform}

\date{}

\author[1]{Kai Diethelm}
\author[2]{Ibrahim Abdullahi Saleh\thanks{Corresponding author. Email: \texttt{muazamibrahim4@gmail.com, Ibrahim.Saleh.s01@osu.cz}}}
\author[3,4]{\v{Z}ivorad Tomovski}

\affil[1]{Faculty of Applied Natural Sciences and Humanities and Institute of Digital Engineering, Technical University of Applied Sciences Würzburg-Schweinfurt, Schweinfurt, Germany}
\affil[2]{Department of Mathematics, Faculty of Sciences, University of Ostrava, Dvorakova 7/70103 Ostrava, Czech Republic}
\affil[3]{Department of Mathematical Analysis and Applications of Mathematics, Faculty of Science, Palacký University Olomouc, Olomouc, Czech Republic}
\affil[4]{Institute for Research and Applications of Fuzzy Modeling, University of Ostrava, Czech Republic}

\maketitle
\vspace{-1cm}

\begin{center}
    \emph{Dedicated to the memory of Professor Paul L. Butzer (1928--2026),\\ 
    a pioneer both in fractional calculus and in the theory and application of the Mellin transform}
\end{center}

\begin{abstract}
\noindent While various formulations of variable-order fractional calculus have emerged in recent years, many existing frameworks struggle to maintain mathematical rigor when applied to scale-invariant systems. In this work, we construct a variable-order analogue of Hadamard fractional derivatives and integral by adapting Scarpi's transform-based perspective combined with a truncated Mellin transform. We embed these operators within the general fractional calculus framework using the Sonine condition and analyze their key analytical properties. As an example use case, we apply these operators to a variable-order relaxation equation with several special cases of variable-order transition functions and implement a Stehfest-based inversion scheme in Python's \texttt{mpmath} module to solve them numerically. The results confirm that this computational approach is particularly well-suited for the logarithmic kernel structures of variable-order Hadamard operators.
\end{abstract}


\vspace{5mm} 


\section{Introduction} \label{sec:intro}
Fractional calculus is the branch of mathematical analysis that extends the concept of integer-order differentiation and integration to non-integer orders providing a powerful tool for modeling complex systems. It challenges conventional notion of calculus by generalizing differentiation and integration from local to non-local operators with memory effects, and opens new avenues of mathematical inquiry in areas such as anomalous diffusion, stochastic processes, viscoelasticity, thermodynamics, statistical mechanics, signal processing, control theory etc. The most common and widely used fractional calculus operators are Riemann-Liouville (RL) and Caputo fractional derivatives. In fact, there are several definitions beyond RL and Caputo (Grünwald-Letnikov, Hadamard, Riesz-Feller, Hilfer, Prabhakar etc.) that lead to different results, making it difficult to establish a systematic theory of linear/nonlinear systems in agreement with the current practice. 

Variable-order fractional calculus extends standard fractional calculus by letting the order of differentiation or integration change dynamically as a function of independent variable. Over the past few decades, numerous formulations of variable-order fractional operators have been proposed in the literature. We mention among the pioneering contributions, the works of Samko and Ross \cite{Samko-Rose1, Samko-Rose2}, Coimbra \cite{Coimbra}, Lorenzo and Hartley \cite{Lorenzo-Hartley}, Kovlev et al.\ \cite{Kovlev1, Kovlev2}, and Pedro et al.\ \cite{Pedro}. Readers seeking a comprehensive overview of this vast domain may consult the reviews by Samko \cite{Samko-Rose3}, Ortigueira et al.\ \cite{Orti}, and Sun et al.\ \cite{Sun-Chang-Zhang,Sun-Chen}. However, while these formulations offer practical applications in physical modeling, they nonetheless inherit the fundamental mathematical limitations identified by Samko and Ross \cite{Samko-Rose1, Samko-Rose2}.

Historically, a naive approach to defining variable-order fractional operators relies on the direct pointwise substitution of a constant order $\mu \in (0,1)$ with an order function 
\[
    \mu: [a,b] \to (0,1)
\]
inside classical integral kernels. In the context of Hadamard fractional calculus, this direct substitution approach has been extensively studied in a series of works by Almeida and co-authors \cite{Almeida-Toress, Almeida, Almeida-Tavares-Toress}. While these formulations are useful and have found applications in different contexts, they suffer from the same setback originally highlighted by Samko and Ross \cite{Samko-Rose1, Samko-Rose2} for the Riemann-Liouville variant: The resulting integral and differential operators formulated by this approach do not generally satisfy a semigroup property, nor do they act as mutual inverse operators.

To overcome these mathematical inconsistencies, alternative paradigms have been sought that construct variable-order operators through operational integral transforms rather than by pointwise substitution of orders in the kernels. For time-fractional differential operators acting on the positive half-line $(\mathbb{R^+})$, the operational foundation was laid by Scarpi \cite{Scarpi1, Scarpi2}, who introduced time-fractional derivatives with time-dependent orders by defining the variable-order action in the Laplace transform domain. This transform-based perspective was later revisited and mathematically formalized by Garrappa et al. \cite{Garrapa-Giusti-Mainardi} within the theory of generalized fractional calculus and Sonine-type kernels, thereby resolving the fundamental algebraic inconsistencies arising in traditional variable-order calculus. While Laplace transform operational methods provide a natural setting for operators of Riemann-Liouville and Caputo type, they are ill-suited for Hadamard operators whose kernels possess the logarithmic type structure described in detail in Definition \ref{def:hfops}
and act naturally on logarithmic scales over intervals of the form $[a,b] \subset (0,\infty)$. The natural operational domain for Hadamard fractional operators is not the Laplace transform, but rather the Mellin transform.

In this paper, we bridge this methodological gap by introducing a rigorous operational framework for the variable-order Hadamard fractional operators through a truncated Mellin transform. Our construction maybe viewed as the Mellin-transform analogue of the transform domain approaches to the variable-order Riemann-Liouville type operators. In this sense, the present work extends the change of perspective philosophy of \cite{Garrapa-Giusti-Mainardi} from the convolution/Laplace-transform structures for the Riemann-Liouville type operators to the convolution/Mellin-transform setting for Hadamard operators. Given the close structural analogy between translation-invariant operators (Riemann-Liouville) associated with convolution/Laplace transform on the one hand and scale-invariant operators (Hadamard) associated with convolution/Mellin transform on the other hand, we adopt throughout this work the conceptual framework and logical structure established in \cite{Garrapa-Giusti-Mainardi}.

The remainder of this paper is structured as follows. In Section~\ref{sec2}, we recall some fundamental concepts and definitions underlying the proposed framework, beginning with relevant function spaces, the truncated Mellin transform and its inverse, the associated Mellin convolution, classical Hadamard fractional operators, and subsequently present the construction of the proposed variable-order Hadamard fractional operators and their operational method within the Mellin transform framework. Section~\ref{sec3} discusses assumptions and constraints on variable-order functions $\mu$. In  Section~\ref{sec:examples}, we present several examples of transition functions relevant to the solution of fractional Hadamard relaxation equation. Section~\ref{sec5} is devoted to the solutions of a Hadamard relaxation equation with variable-order. Finally, Section~\ref{sec6} offers insight into higher-order operators as well as a generalization of the operational framework, and Section~\ref{sec7} summarizes the main findings and discusses future directions.

\section{Main Tools and Fundamental Definitions}\label{sec2}

To establish the proposed variable-order Hadamard fractional calculus in the modified Mellin transform framework, we begin by recalling the essential concepts of Mellin transforms, together with Hadamard fractional operators which are necessary for our setup.

\subsection{The Truncated Mellin Transform}\label{subsec:2.1}

First, we consider the set $AC_\Theta[1,X]$ of functions which are logarithmically absolutely continuous on the interval $[1,X]$, i.e.\ the set of functions $f : [1, X] \to \mathbb R$ for which 
\begin{equation}
   \label{REP1} f(x) = f(1) + \int_{1}^{x}\Theta f(s)\frac{ds}{s}, \quad x \in [1, X],
\end{equation}
where $\Theta$ denotes the Hadamard differential operator
\begin{equation}
    \label{eq:Theta}
    \Theta f(x) := x \frac{d}{dx} f(x).
\end{equation}
The space $AC_\Theta[1,X]$ is equipped with the norm  
\[
    \| f \|_{AC_\Theta[1,X]} := |f(1)| + \|\Theta f\|_{L^1\left([1,X],\frac{dx}{x}\right)} = |f(1)|+ \int_{1}^X |\Theta f(x)|\frac{dx}{x}
\]
where 
\[ 
    L^1\left([1,X],\frac{dx}{x}\right) 
    := \left\{g: [1,X] \to \mathbb{R} : \int_{1}^X |g(x)|\frac{dx}{x} < \infty \right\}
\] 
is equipped with the norm 
\[ 
    \|g\|_{L^1\left([1,X],\frac{dx}{x}\right)} 
    := \int_{1}^X |g(x)|\frac{dx}{x} .
\] 
Similarly, we define the set $AC_\Theta^n[1,X]$ of functions whose $m$th Hadamard derivative is absolutely continuous for $m = 0, 1, \ldots, n-1$, i.e.\ the set of functions $f$ for which we have the identity
\[
    f(x)=\sum_{m=0}^{n-1}\frac{(\Theta f)(1)}{m!}(\log x)^m +\frac{1}{(n-1)!}\int_{1}^{x}\left(\log\frac{x}{s}\right)^{n-1}\Theta^{n} f(s)\frac{ds}{s}.
\]
This space is equipped with the norm
\[
    \|f\|_{AC_\Theta^n[1,X]}:=  \sum_{m=0}^{n-1}|\Theta^m f(1)|+ \int_{1}^X |\Theta^n f(x)|\frac{dx}{x}.
\]

The classical Mellin transform $\mathcal M$ with
\[
    \mathcal M[f](s) := \int_{0}^{\infty} x^{s-1} f(x) dx 
\]
plays a fundamental role in the Riemann-Liouville version of fractional calculus \cite{Luchko-Kiry} and its Caputo variant. 
Our goal here is to develop the fundamentals of a corresponding theory based on Hadamard's version of fractional calculus. In this context, the following modification of the classical Mellin transform and its associated convolution operation turn out to be important tools.

\begin{defn}
    The truncated Mellin integral transform $F_1 = \mathcal M_1 [f]$ of $f : [1,\infty) \to \mathbb{C}$ is defined as
    \begin{equation}\label{MT}
     F_{1}(s) := \mathcal{M}_1[f](s) 
        := \int_{1}^{\infty} x^{s-1} f(x) dx 
    \end{equation}
    for all $s \in \mathbb C$ for which the integral on the right-hand side 
    of eq.~\eqref{MT} exists.

    The convolution product of two functions $g,f:[1,\infty)\to\mathbb{C}$ 
    corresponding to the truncated Mellin transform, sometimes
    also called the \emph{Hadamard-Mellin convolution}, is defined by
    \begin{equation}\label{HMC}
        (g\star_{\mathcal M_1} f)(x) = \int_{1}^{x}g\left(\frac{x}{t}\right)f(t)\frac{dt}{t}.
    \end{equation}
    whenever $f$, $g$ and $x$ are such that the integral on the right-hand side
    of eq.\ \eqref{HMC} exists.
\end{defn}

\begin{remark}
    Throughout this paper, we will frequently make use of the notational convention
    indicated in eq.~\eqref{MT}: Functions in the physical domain will be represented by
    lowercase (latin or greek) letters, and their respective truncated Mellin transforms
    are denoted by the corresponding uppercase letter and an additional subscript ``1'' 
    to indicate the truncation point of the Mellin integral.
\end{remark}

We refer our readers to the exhaustive discussion in \cite{Bry-Mari,BBMS, Butzer-Jan, Kilbas-5, Kilbas-Srivastava, Luchko, Luchko-Kiry} for details about the standard Mellin transform $\mathcal M$ and its associated convolution product $\star_{\mathcal M}$. Here, we emphasize that they only differ from the truncated versions introduced in eqs.~\eqref{MT} and \eqref{HMC} above in the lower bounds of both integrals (which are zero in the classical definitions) and the 
upper bound of the convolution integral in \eqref{HMC} (which is $\infty$ in the classical form).

The following statement is immediately evident:
\begin{prop}
    Assume that $s \in \mathbb C$ and $f : [1, \infty) \to \mathbb C$ are such that
    $\mathcal M_1[f](s)$ exists. Then, $\mathcal M_1[f](t)$ exists for all $t \in \mathbb C$
    with $\re t < \re s$.
\end{prop}

The inverse of the truncated Mellin transform can be computed as follows:
\begin{prop}
    \label{prop:inv-mellin}
    Let $F_1$ be the truncated Mellin transform of the function $f:[1, \infty) \to \mathbb C$,
    and assume that $\tilde s \in \mathbb C$ is such that $F_1(\tilde s)$ exists.
    Then
    \begin{equation}\label{IMT}
        f(x) = \mathcal{M}_1^{-1}[F_1](x) 
        = \frac 1 {2 \pi \text i} \int_{\sigma - \text i \infty}^{\sigma + \text i \infty} x^{-s}F_{1}(s)ds,\quad x\ge 1
    \end{equation}
    where $\sigma \in \mathbb R$ is a constant chosen such that $\sigma < \re \tilde s$, 
    so that $\sigma$ lies strictly within the fundamental strip of convergence for $F_{1}(s)$.
\end{prop}

\begin{proof}
    Let $\tilde f : [0, \infty) \to \mathbb C$ be given by
    \[
        \tilde f(x) := \begin{cases}
                            0 & \text{ if } x < 1, \\
                            f(x) & \text{ else.}
                        \end{cases}
    \]
    By definition, it is then clear that 
    \[
        F_1(s) = \mathcal M_1[f](s) = \mathcal M[\tilde f](s) .
    \]
    Thus, 
    \[
        \tilde f(x) = \mathcal M^{-1}[F_1](x)
    \]
    holds for all $x > 0$ and therefore, a forteriori, for $x \ge 1$.
    The statement then follows from the well known representation of the inverse $\mathcal M$ of the classical Mellin transform \cite[p.~xix]{Bry-Mari} and the fact that $\tilde f$ and $f$ coincide on $[1, \infty)$.
\end{proof}

\begin{remark}\label{Rmk2.1}
As a consequence of restricting the domain of the Mellin transform from the standard domain $[0,\infty)$ to $[1,\infty)$, it is worth mentioning how some fundamental properties of the standard Mellin transform, which we may need in the sequel, are affected. Some remain unchanged, while others require suitable modifications. The standard results may be found, e.g., in \cite{Luchko-Kiry}. Denoting the standard Mellin transforms of $f$ and $g$ by $F$ and $G$, respectively, 
and their truncated Mellin transforms by $F_1$ and $G_1$, the summary of our comparison is as follows, where we always assume that the involved functions are sufficiently well behaved:
\begin{enumerate}[(i)]
\item \textit{Convolution Theorem}
\[
    \begin{array}{rrcl}
    \text{Standard:} & \mathcal{M}[(g\star_{\mathcal M} f)](s) & = & G(s) F(s), \\
    \text{Truncated:}  & \mathcal{M}_1[(g\star_{\mathcal M_1} f)](s) & = & G_1(s) F_1(s).
    \end{array}
\]
Therefore, the convolution theorem does survive on $[1,\infty)$ if the standard Mellin convolution is replaced by the Hadamard-Mellin convolution. In practice, this amounts to a truncation of the domain of integration in the convolution, which implies that all variables remain inside $[1,\infty)$. This is exactly what we need for our framework.

\item \textit{Derivative}
\[
    \begin{array}{rrcl}
    \text{Standard:} & \mathcal{M}[\Theta f](s) & = & -sF(s), \\
    \text{Truncated:}  & \mathcal{M}_1[\Theta f](s) & = & - s F_1(s) - f(1).
    \end{array}
\]
The standard Mellin transform treats the Hadamard differential operator beautifully because the boundary terms vanish at both $0$ and $\infty$. The truncated Mellin transform, on the other hand, picks up a boundary correction term $-f(1)$, which makes it behave exactly like a Laplace transform where derivatives introduce initial conditions (e.g., $\mathcal{L}[f'](s) = s \mathcal L[f](s) -f(0))$.

\item  \textit{Multiplication by natural logarithm function $(\log x)$} 
\[
    \begin{array}{rrcl}
    \text{Standard:} & \mathcal{M}[\log \times f](s) & = & F'(s), \\
    \text{Truncated:}  & \mathcal{M}_1[\log \times f](s) & = & F_1'(s).
    \end{array}
\]
This property remains exactly the same. This is because $\log x$ maps nicely into the exponent via $\frac{d}{ds}(x^{s-1})=x^{s-1}\log x$, and the boundary of the integration domain does not depend on $s$.

\item  \textit{Multiplication by power function $(x^\lambda)$} 
\[
    \begin{array}{rrcl}
    \text{Standard:} & \mathcal{M}[(\cdot)^\lambda \times f](s) & = & F(s + \lambda), \\
    \text{Truncated:}  & \mathcal{M}_1[(\cdot)^\lambda \times f](s) & = & F_1(s + \lambda).
    \end{array}
\]
This property also remains the same because the power shift of $x$ does not affect the boundaries of the integral. 

\item  \textit{Dilation Property} 
\[
    \begin{array}{rrcl}
    \text{Standard:} & \mathcal{M}[f(a \cdot)](s) & = & a^{-s} F(s) \quad (a > 0),\\
    \text{Truncated:}  & \mathcal{M}_1[f(a \cdot)](s) & = & a^{-s} F_a(s).
    \end{array}
\]
Here, $F_a(s)$ denotes the truncated Mellin transform of $f$ with lower bound truncation of the integration range at $a$ instead of at $1$. Thus, this property is lost except for the trivial case $a = 1$. 
\end{enumerate}
All these properties can be verified by elementary calculations.
\end{remark}

\subsection{Hadamard Fractional Operators}\label{subsec:2.2}

We now define the fractional operators that we will use.
\begin{defn}
\label{def:hfops}
Let $0 < \mu < 1$.
\begin{enumerate}[(a)]
\item 
The \emph{Hadamard fractional integral} of order $\mu$ is defined via a Hadamard-Mellin convolution (which is of Volterra type) with a logarithmic kernel, viz.
\begin{equation}
 \label{HI} 
 \prescript{\text H}{}I^{\mu}_{1} f (x) 
    := [k_\mu \star_{\mathcal M_1} f] (x)
    = \int_{1}^{x}k_\mu\left(\frac{x}{t}\right)f(t)\frac{dt}{t},
    \quad x>1, \quad \text{ with } k_\mu(u) := \frac{(\log{u})^{\mu-1}}{\Gamma(\mu)}.
\end{equation}

\item 
The corresponding \emph{Hadamard-Riemann-Liouville fractional derivative} is defined by
\begin{equation}
  \label{HRL}
  \prescript{\text{HR}}{}D^{\mu}_{1}f(x) 
  := \Theta [h_\mu \star_{\mathcal M_1} f] (x)
  = \Theta\int_{1}^{x}h_\mu\left(\frac{x}{t}\right)f(t)\frac{dt}{t},
  \quad x>1, \quad \text{with } h_\mu(u) := \frac{(\log{u})^{-\mu}}{\Gamma(1-\mu)}
\end{equation}
where we recall from eq.\ \eqref{eq:Theta} that $\Theta=x\frac{d}{dx}$ denotes the Hadamard differential operator.

\item 
Finally, the \emph{Hadamard-Caputo} fractional derivative is obtained by regularizing the Hadamard-Riemann-Liouville derivative through the action of the Hadamard derivative on the function prior to fractional integration, namely
\begin{equation}
 \label{HC} 
 \prescript{\text{HC}}{}D^{\mu}_{1}f(x) 
 := h_\mu \star_{\mathcal M_1} (\Theta f) (x)
 = \int_{1}^{x}h\left(\frac{x}{t}\right)\Theta f(t)\frac{dt}{t},\quad x>1, 
\end{equation}
where $h_\mu$ is as in eq.~\eqref{HRL}.
\end{enumerate}
\end{defn}

In view of our assumption that $0 < \mu < 1$ that we have imposed in Definition \ref{def:hfops}
and noting that $h_\mu = k_{1-\mu}$,
it is clear that the operators defined there are connected by the relations
\begin{align*}
    \prescript{\text{HR}}{}D^{\mu}_{1}f(x) &= \Theta [\prescript{\text H}{}I^{1-\mu}_{1} f](x) \\
\intertext{and}
    \prescript{\text{HC}}{}D^{\mu}_{1}f(x) &= \prescript{\text H}{}I^{1-\mu}_{1}[\Theta f](x).
\end{align*}

An essential property of the derivative \eqref{HC} is that it acts as the left-inverse of the integral \eqref{HI}. More precisely, for sufficiently regular functions, one has 
\[
    \prescript{\text{HC}}{}D^{\mu}_{1}\prescript{\text H}{}I^{\mu}_{1}f(x) = f(x),
\] 
while 
\[
    \prescript{\text H}{}I^{\mu}_{1}\prescript{\text{HC}}{}D^{\mu}_{1}f(x) = f(x) - f(1).
\] 
These identities constitute the Hadamard analogue of the Fundamental Theorem of Fractional Calculus (FTFC) (see, e.g., \cite{Jarad-Bilyamin}), and show that the Hadamard-Caputo derivative naturally incorporates the initial value at the truncation boundary $x=1$. Consequently, initial value problems involving Hadamard-Caputo derivatives can be formulated using classical initial conditions specified at $x=1$, making them particularly suitable for applications and operational formulations. Throughout this work, we shall henceforth employ the Hadamard-Caputo derivative as the principal differentiation operator. Nevertheless, the corresponding results may be reformulated in terms of the Hadamard-Riemann-Liouville derivative with only minor modifications.

Before introducing the variable-order operators in the framework of the truncated Mellin transform, we briefly recall the transforms of \eqref{HI}, \eqref{HC} and their corresponding kernels that will be used throughout the sequel. First, we have  

\begin{equation}
\label{REP8}  
H_{\mu,1}(s) := \mathcal{M}_1[h_\mu](s) = (-s)^{\mu-1}
\quad \text{and} \quad 
K_{\mu,1}(s) := \mathcal{M}_1[k_\mu](s) = (-s)^{-\mu}
\quad \text{for } \re s < 0, 
\end{equation}
so by the convolution and differentiation theorems from Remark \ref{Rmk2.1}, one has
\begin{subequations}
   \label{REP9} 
   \begin{align}
   \mathcal{M}_1[\prescript{\text H}{}I^{\mu}_{1}f](s) 
   &= \mathcal{M}_1[ k_\mu \star_{\mathcal M_1} f](s)
   = \mathcal{M}_1[ k_\mu ](s) \mathcal M_1 [f](s)
   = (-s)^{-\mu} F_1(s) \\
\intertext{and}
    \nonumber
   \mathcal{M}_1[\prescript{\text{HC}}{}D^{\mu}_{1}f](s)
   &= \mathcal{M}_1[\prescript{\text H}{}I^{1-\mu}_{1}(\Theta f)](s)
    = \mathcal{M}_1 [k_{1-\mu} \star_{\mathcal M_1} (\Theta f)] (s)
    = \mathcal{M}_1 [k_{1-\mu}](s) \mathcal{M}_1 [\Theta f](s)\\
   & = (-s)^{\mu-1} \left( -s F_1(s) - f(1) \right)
   = (-s)^\mu F_1(s) - (-s)^{\mu-1} f(1).
   \end{align}
\end{subequations}

\subsection{Variable-order Hadamard Fractional Operators}\label{subsec:2.3}

Now we are in a position to provide the variable-order generalization of the derivative operator \eqref{HC} by adopting the idea presented by Scarpi in \cite{Scarpi1, Scarpi2, Scarpi3}, which was further developed and formalized by Garrappa et al.\ \cite{Garrapa-Giusti-Mainardi} into the framework of the theory of generalized fractional derivatives studied in \cite{Luchko-1, Luchko-2, Luchko-3, Kuchbe}. Scarpi's idea was to interpret the order of the fractional derivative ($\mu$ in our notation) not to be a constant but to be a function depending on the independent variable of the fractional operator and to define the kernel of the associated fractional operators via Laplace transforms, i.e.\ to work in the Laplace domain instead of the time domain, provided the Laplace transform of $\mu$ exists. In our case, we have to replace the Laplace convolutions and transforms by Hadamard-Mellin convolutions and truncated Mellin transforms since, as seen in Subsection \ref{subsec:2.2}, they fit naturally into the framework of Hadamard fractional operators. Thus, we formulate the variable-order extension of the derivative \eqref{HC} by generalizing the representation \eqref{REP8} within the truncated Mellin transform domain of the kernel $h$ rather than in the physical scaling domain.

To this end, let $\mu:[1,\infty)\to (0,1)$ be a locally integrable function and define
\[
    M_1(s):= \mathcal{M}_1[\mu](s) = \int_1^{\infty} x^{s-1} \mu(x) dx
\] 
to be the truncated Mellin transform of $\mu$.
In the special case when $\mu(x)\equiv \tilde \mu$ with some constant $\tilde \mu$, we obtain
\[
    M_1(s) = -\frac{\tilde \mu}{s}, \quad \re s < 0, 
\] 
and so in this case the representation \eqref{REP8} can be recast in terms of $M_1$ as  
\begin{equation}
\label{REP10} 
    H_{\mu,1}(s) = (-s)^{(-s) M_1(s) - 1}
    \quad \text{and} \quad
    K_{\mu,1}(s) = (-s)^{-(-s)M_1(s)},\quad \re s < 0. 
\end{equation}
Following Scarpi's construction \cite{Scarpi1}, we then introduce the following concept.

\begin{defn}
\label{def:hcv}
Let $\mu:[1,\infty)\to (0,1)$ be a locally integrable function with its truncated Mellin transform denoted by $M_1$, and let $f\in AC_\Theta[1,X)$. The Hadamard-Caputo fractional derivative of variable order $\mu$ is defined as
\begin{equation}
 \label{SHC} 
 \prescript{\text{HC}}{}D^{\mu}_{1}f(x) 
 := \Theta [h_\mu \star_{\mathcal M_1} f](x) - h_\mu(x) f(1)
 = \Theta\int_{1}^{x}h_{\mu}\left(\frac{x}{t}\right) f(t)\frac{dt}{t} - h_{\mu}(x)f(1), \quad x>1,
\end{equation}
where $h_{\mu}$ denotes the inverse truncated Mellin transform of $H_{\mu,1}$
and $H_{\mu,1}$ is as in eq.~\eqref{REP10}, viz.
\[
    h_\mu (x) := \mathcal{M}_1^{-1} [H_{\mu,1}](x),\quad 
    H_{\mu,1} (s) = (-s)^{(-s)M_1(s)-1},\quad \re s < 0.
\]
\end{defn}

\begin{remark}
    For our construction, we need the function $\mu$ to possess a truncated Mellin transform. Therefore, it must be defined (at least) on the interval $[1, \infty)$, even if one actually only wants to evaluate $\prescript{\text{HC}}{}D^{\mu}_{1}f(x)$ for $x \in [1, X]$ with some $X < \infty$.
\end{remark}

Definition \ref{def:hcv} is analog to Scarpi's fractional derivative of variable order in terms of Hadamard-Caputo fractional derivative. From both the analytical and operational perspectives, it is advantageous to express the proposed variable-order operator in the standard Hadamard-Caputo form. Such a representation not only facilitates the analysis of its mathematical properties, including inverse relations and initial value problems, but also preserves the logarithmic structure of Hadamard fractional calculus. Moreover, it remains fully compatible with the truncated Mellin transform and the associated Hadamard-Mellin convolution, thereby providing a natural framework for the development of an operational calculus. Thus, we have the following proposition.

\begin{prop}\label{pro}
 Let $\mu:[1,\infty) \to(0,1)$ be a locally integrable function, and let $M_1$ denote its truncated Mellin transform. Suppose that 
 \[
    H_{\mu,1} (s) = (-s)^{(-s)M_1(s)-1}
 \]
 as in \eqref{REP10} and that
 $h_{\mu}$ is the inverse truncated Mellin transform of $H_{\mu,1}$. If $f\in AC_\Theta[1,X)$ then
 \begin{equation}
   \label{eq12}  
   \prescript{\mathrm{HC}}{}D^{\mu}_{1}f(x) = h_{\mu}\star_{\mathcal M_1}(\Theta f) (x)
 \end{equation}
 almost everywhere.
\end{prop}

\begin{proof}
    Since  $f\in AC_\Theta[1,X]$, we know that $f$ has the representation \eqref{REP1}. Substituting this representation into the integral in \eqref{SHC}, we have 
    \[
        \int_{1}^{x}h_{\mu}\left(\frac{x}{t}\right) f(t)\frac{dt}{t}
        = f(1)\int_{1}^{x}h_{\mu}\left(\frac{x}{t}\right)\frac{dt}{t} 
            +\int_{1}^{x}h_{\mu}\left(\frac{x}{t}\right)\left( \int_{1}^t\Theta f(y)\frac{dy}{y}\right)\frac{dt}{t}.
    \] 
    Applying Fubini's theorem to interchange the order of integration in the second term, we get 
    \begin{equation}
        \label{eq:proof-hc-1}
        \int_{1}^{x}h_{\mu}\left(\frac{x}{t}\right) f(t)\frac{dt}{t}
        = f(1)\int_{1}^{x}h_{\mu}\left(\frac{x}{t}\right)\frac{dt}{t} 
            +\int_{1}^{x}\left(\int_{y}^xh_{\mu}\left(\frac{x}{t}\right)\frac{dt}{t}\right)\Theta f(y)\frac{dy}{y}.        
    \end{equation}
    Now we notice that
    \[
        x \frac{d}{dx} \int_1^x h_\mu\left( \frac x t \right) \frac{dt}t
        = x \left[ 
                h_\mu(1) \frac 1 x + \int_1^x h_\mu' \left( \frac x t \right) \frac{dt}{t^2}
            \right]
        = h_\mu(1) - \int_x^1 h_\mu'(u) du 
        = h_\mu(x)
    \]
    by the standard rule for differentiating a parameter integral with respect to its parameter
    and the straightforward substitution $u = x/t$. In a similar way, we also obtain 
    \[
        x \frac{d}{dx} \int_{1}^{x}\left(\int_{y}^xh_{\mu}\left(\frac{x}{t}\right)\frac{dt}{t}\right)\Theta f(y)\frac{dy}{y}
        = \int_1^x h_\mu \left(\frac{x}{t}\right) \Theta f(y) \frac{dy} y.
    \]
    Thus, applying the Hadamard differential operator $\Theta$ from eq.~\eqref{eq:Theta} to both sides of \eqref{eq:proof-hc-1} gives 
    \[
        \Theta\int_{1}^{x}h_{\mu}\left(\frac{x}{t}\right) f(t)\frac{dt}{t}
        = h_{\mu}(x)f(1) + \int_{1}^{x}h_{\mu}\left(\frac{x}{y}\right)\Theta f(y)\frac{dy}{y},
    \] 
    which, together with eq.~\eqref{SHC}, yields the desired statement.
\end{proof}

Clearly, when the order function $\mu$ is constant, say $\mu(x)\equiv \tilde\mu\in(0,1)$, the proposed variable-order operator coincides with the classical Hadamard-Caputo fractional derivative. Hence, the present construction provides a genuine extension of the constant-order Hadamard fractional calculus to the variable-order setting. Moreover, by applying the truncated Mellin transform to \eqref{eq12} and using the convolution theorem together with the operational identity for the Hadamard differential operator, one obtains
\begin{equation}
   \label{REP13} 
   \mathcal{M}_1[\prescript{\text{HC}}{}D^{\mu}_{1}f](s)
        = (-s)^{(-s)M_1(s)} F_1(s)-(-s)^{(-s)M_1(s)-1}f(1).
\end{equation}

In general, for an arbitrary admissible variable-order function $\mu$, the kernel $h_\mu = \mathcal M_1^{-1} [H_{\mu,1}]$ cannot be expressed in closed form. Consequently, the practical implementation of the proposed operator relies on suitable analytical or numerical approximations of the inverse truncated Mellin transform. Computational strategies for constructing and approximating the kernel will be discussed in the subsequent sections.

To complement the proposed variable-order Hadamard-Caputo fractional derivative, it is desirable to construct a corresponding Hadamard fractional integral which serves as its inverse in the sense of the Fundamental Theorem of Fractional Calculus. Accordingly, we seek a Hadamard-Mellin convolution operator 
\begin{equation}
    \label{VHI}
    \prescript{\text H}{}I^{\mu}_{1}f(x)= (k_{\mu}\star_{\mathcal M_1} f)(x),
\end{equation}
whose kernel $k_\mu$ is chosen so that 
\[ 
    \prescript{\text{HC}}{}D^{\mu}_{1}\prescript{\text H}{}I^{\mu}_{1}f(x) = f(x)
\] 
and 
\[ 
    \prescript{\text H}{}I^{\mu}_{1}\prescript{\text{HC}}{}D^{\mu}_{1}f(x) = f(x)-f(1)
\] 
for every  $f\in AC_\Theta[1,X]$.

For the above relations to hold, the kernels $k_\mu$ and $h_\mu$ must satisfy the Hadamard-Sonine relation 
\begin{equation}
   \label{REP14} 
   ( h_\mu\star_{\mathcal M_1} k_{\mu})(x) = 1, \quad x> 1.
\end{equation}
In this case, the pair $(h_\mu, k_\mu)$ is called the Hadamard-Sonine pair. This is the logarithmic counterpart of the classical Sonine relation associated with Volterra convolutions \cite{Luchko-1, Kuchbe, Samko-Kadoso1, Samko-Kadoso2}. Indeed, under the logarithmic change of variables 
\[
    f(x)\to g(t)=f(e^t), \quad x=e^t, \quad t=\log {x},
\] 
our truncated Mellin transform on $[1,\infty)$ is isomorphic to the classical Laplace transform on $(0,\infty)$. Consequently, the theory of Sonine kernels developed in the Laplace setting for generalized fractional calculus in \cite{Luchko-1, Luchko-2} naturally extends to the Hadamard framework through this correspondence. This isomorphism preserves the convolution structure, the associated integral and differential operators, and the corresponding operational calculus. The correspondence between these two frameworks is summarized by the commutative diagrams
\begin{equation}
    \label{eq:comm-diag-1}
\begin{tikzcd}[column sep=5.5em, row sep=4em]
f(x): x\in [1,\infty)
\arrow[r, "\mathcal{M}_1"]
\arrow[d, "\substack{x=e^{t}\\ \cong}"']
&
\mathcal{M}_1[f](s)
\arrow[d, "\cong"]
\\
g(t): t\in(0,\infty)
\arrow[r, "\mathcal{L}"']
&
\mathcal{L}[g](s).
\end{tikzcd}
\qquad \text{ where }
\mathcal{M}_1[f](s) = \mathcal{L}[g](-s)
\end{equation}
and
\begin{equation}
    \label{eq:comm-diag-2}
\begin{tikzcd}[column sep=5.5em, row sep=4em]
f(x),\Bar{f}(x):[1,x]
\arrow[r, "\star_{\mathcal M_1}"]
\arrow[d, "\substack{x=e^{t}\\ \cong}"']
&
(f\star_{\mathcal M_1}\Bar{f})(x)
\arrow[d, "\cong"]
\\
g(t),\Bar{g}(t): [0,t]
\arrow[r, "*_\mathcal{L}"']
&
(g*_\mathcal{L}\Bar{g})(t)
\end{tikzcd}
\qquad \text{ where }
(f \star_{\mathcal M_1} \Bar f) (x) = (g \star_{\mathcal L} \Bar g) (\log x) .
\end{equation}
Determining the complementary kernel $k_\mu$ directly from the convolution identity \eqref{REP14} is generally a difficult task. However, the problem becomes considerably more tractable in the truncated Mellin domain, where the Hadamard-Mellin convolution is transformed into pointwise multiplication. So, if 
\[
    H_{\mu,1}(s)=\mathcal{M}_1[h_\mu](s),
\] 
then the truncated Mellin transform of the associated integral kernel is formally given by 
\[
    K_{\mu,1}(s) = (-s)^{-(-s)M_1(s)}=\frac{1}{(-s)H_{\mu,1}(s)},\quad \re s<0,
\] 
provided that $H_{\mu,1}(s) \neq 0$. The corresponding kernel $k_\mu$ is then recovered through the inverse truncated Mellin transform, i.e.\ 
\begin{equation}
    \label{eq:def-K}
    k_\mu(x)=\mathcal{M}_1^{-1}[K_{\mu,1}](x).
\end{equation}

\begin{thm}
\label{thm:ft-sg}
 Let $\mu: [1,\infty) \to (0,1)$ be a locally integrable function, and let $M_1$ denote its truncated Mellin transform. Suppose $f\in AC_\Theta[1,X]$, then we have:
\begin{enumerate}[(i)]
\item The variable-order Hadamard fractional integral $\prescript{\rm H}{}I^{\mu}_{1}$ given in \eqref{VHI} with the kernel $k_\mu$ from \eqref{eq:def-K} and the associated Hadamard-Caputo fractional derivative $\prescript{\rm{HC}}{}D^{\mu}_{1}$ from \eqref{SHC} satisfy the Fundamental Theorem of Fractional Calculus, viz.
\[ 
    \prescript{\rm{HC}}{}D^{\mu}_{1}\prescript{\rm H}{}I^{\mu}_{1} f(x) = f(x).
\] 
\item Suppose further that $\beta:[1,\infty) \to (0,1)$ is another locally integrable function with its truncated Mellin transform $B_1$, then we have the semigroup property
\[
    \prescript{\mathrm{H}}{}I^{\mu}_{1} \prescript{\mathrm{H}}{}I^{\beta}_{1} f(x)
    = \prescript{\mathrm H}{}I^{\beta}_{1} \prescript{\mathrm H}{}I^{\mu}_{1} f(x)
    = \prescript{\mathrm H}{}I^{\mu+\beta}_{1} f(x).
\]
\end{enumerate}
\end{thm}

\begin{proof}
\begin{enumerate}[(i)]
\item Since $(h_\mu, k_\mu)$ is a Hadamard-Sonine pair, it follows from the considerations above that 
$k_\mu$ is given by \eqref{eq:def-K}. Therefore, our representations of the truncated Mellin transforms of $k_\mu$ and $h_\mu$ derived above imply that
\[
    H_{\mu,1}(s) K_{\mu,1}(s) = (-s)^{-1},\quad \re s < 0.
\] 
Since $\mathcal{M}_1^{-1}[H_{\mu,1}K_{\mu,1}](x)= ( h_\mu\star_{\mathcal M_1} k_{\mu})(x)$ and $\mathcal{M}_1^{-1}[(- \cdot)^{-1}](x) = 1$, it follows that the pair $(h_\mu, k_\mu)$ satisfies \eqref{REP14}, hence the result follows.
\item Since 
\[
    \prescript{\text H}{}I^{\mu}_{1}\prescript{\text H}{}I^{\beta}_{1}f(x)
    = (k_{\mu}\star_{\mathcal M_1}k_{\beta}\star_{\mathcal M_1} f)(x),
\] 
one has by the convolution theorem
\[
    \mathcal{M}_1\left[k_{\mu}\star_{\mathcal M_1}k_{\beta}\star_{\mathcal M_1} f\right](s)
    = \mathcal{M}_1\left[k_{\beta}\star_{\mathcal M_1}k_{\mu}\star_{\mathcal M_1} f\right](s)
    =(-s)^{-(-s)[M_1(s)+B_1(s)]}F_1(s),
\] 
which implies the desired result.
\end{enumerate}
\end{proof}

\subsection{Connections Between the Hadamard-Caputo and the Classical Caputo Differential Operators}
\label{subs:hc-c}

In the constant-order case, it is a straightforward matter to prove the relation
\begin{equation}
    \label{eq:hc-c}
    \prescript{\text{HC}}{}D^{\mu}_{1} f(x) = \left(\prescript{\text{C}}{}D^{\mu}_{0} g \right) (\log x)
\end{equation}
when the functions $f$ and $g$ are related by $f(x) = g(\log x)$. (We will provide an explicit proof below.) Therefore, the Hadamard-Caputo differential operator of constant order is very closely related to its standard Caputo counterpart, and hence one can conclude many properties of Hadamard-Caputo derivatives from established results about Caputo derivatives (or vice versa) in this case.
In view of our developments above, it is then of interest to find out whether the relation \eqref{eq:hc-c} remains valid in the variable-order case. The following result clarifies this matter.

\begin{thm}
    \label{thm:hc-c-var}
    Let $\mu:[1,\infty) \to (0,1)$ be a continuous function, and let $M_1$ denote its truncated Mellin transform that we assume to be defined on $\{ z \in \mathbb C : \re z < 0 \}$. Moreover, let
    $\alpha:[0, \infty) \to (0,1)$ be defined by $\alpha(x) = \mu(\text e^x)$.
    Then
    \begin{equation}
        \label{eq:hc-c-var}
        \prescript{\text{HC}}{}D^{\mu}_{1} f(x) = \left(\prescript{\text{C}}{}D^{\alpha}_{0} g \right) (\log x)
    \end{equation}
    where the functions $f$ and $g$ are related by $f(x) = g(\log x)$ and $\prescript{\text{C}}{}D^{\alpha}_{0}$ denotes the variable-order Caputo differential operator in the sense of Scarpi \cite{Garrapa-Giusti-Mainardi, Scarpi1, Scarpi2, Scarpi3} with order function $\alpha$.
\end{thm}

\begin{remark}
	\label{rmk:hc-c}
	The situation in the variable-order case is thus much the same as in the constant-order case: All results about the main properties of variable-order Caputo operators can be carried over in a relatively direct way to the corresponding variable-order Hadamard-Caputo operators, and no independent investigation of the latter is necessary. 
\end{remark}

\begin{remark}
	We had already seen in Theorem \ref{thm:ft-sg} above that the application of Scarpi's construction principles leads to a definition of variable-order fractional differential operators with extremely desirable properties like a semigroup property and the fundamental theorem of calculus. Therefore, this approach is clearly preferable to other ways of defining variable-order differential operators. The observation of Remark \ref{rmk:hc-c} provides another argument that supports this point of view.
\end{remark}

\begin{proof}
    From \eqref{eq:comm-diag-1}, we see that the Laplace transform $A(s) := \mathcal L[\alpha](s)$ of $\alpha$ exists if $\re s > 0$ and that $M_1(s) = A(-s)$. Moreover, \cite[Proposition 2.1]{Garrapa-Giusti-Mainardi} implies the representation
    \[
        \left(\prescript{\text{C}}{}D^{\alpha}_{0} g \right) (\log x)
        = \left( \phi_\alpha \star_{\mathcal L} g' \right) (\log x)
        \quad  \mbox{ where } \quad
        \phi_\alpha = \mathcal L^{-1} \Phi_\alpha
        \quad  \mbox{ with } \quad
        \Phi_\alpha(s) = s^{s \mathcal A(s) - 1}
    \]
    for the right-hand side of eq.~\eqref{eq:hc-c-var}. In view of the definition of $H_{\mu,1}$, we can also deduce
    \begin{equation}
        \label{eq:H-Phi}
        H_{\mu,1}(s) = (-s)^{-s M_1(s)-1}
            = (-s)^{-s A(-s) - 1}
            = \Phi_\alpha(-s)
            \quad \text{ for } \re s < 0.
    \end{equation}
    Furthermore, by Proposition \ref{pro} and the commutative diagram \eqref{eq:comm-diag-2},
    \[
        \prescript{\mathrm{HC}}{}D^{\mu}_{1}f(x) 
        = \left( h_{\mu}\star_{\mathcal M_1}(\Theta f) \right) (x)
        = \left( \bar h_\mu \star_{\mathcal L} \bar f \right) (\log x)
    \]
    where 
    \begin{equation}
        \label{eq:const-var-relation}
        \bar h_\mu(s) = h_\mu (\text e^s)
        \quad \mbox{ and } \quad
        \bar f(s) = \Theta f(\text e^s).
    \end{equation}
    In combination with the relationship $f(x) = g(\log x)$ above, the second of these identities implies
    \[
        \bar f(s) 
        = \left( \Theta f \right) (\text e^s) 
        = \left( \Theta [g(\log(\cdot))] \right) (\text e^s) 
        = \left[ x g'(\log x) \cdot \frac 1 x \right]_{x = \text e^s}
        = g'(s).
    \]
    Therefore, it follows that the left-hand side of eq.~\eqref{eq:hc-c-var} can be written in the variable-order case as
    \[
        \prescript{\mathrm{HC}}{}D^{\mu}_{1}f(x) 
        = \left( \bar h_\mu \star_{\mathcal L} g' \right) (\log x).
    \]
    Clearly, the relation \eqref{eq:hc-c-var} is valid in the variable-order case if and only if its right-hand side coincides with its left-hand side, and from our considerations above it is evident that this is the case if and only if $\bar h_\mu = \phi_\alpha$ or, in more detail,
    \[
        \mathcal M_1^{-1} [H_{\mu, 1}](\text e^t) = \mathcal L^{-1} \Phi_\alpha (t),
        \qquad t > 0.
    \]
    But this is an immediate consequence of the relations \eqref{eq:H-Phi} and \eqref{eq:comm-diag-1} and the invertibility of the Laplace and truncated Mellin transforms.
\end{proof}

\section{Sufficient Assumptions on the Variable Order}\label{sec3}

The construction of variable-order fractional calculus requires certain assumptions on the order function $\mu$. Indeed, not every locally integrable function 
\[
    \mu:[1,\infty) \to (0,1)
\] 
generates a pair of variable-order Hadamard fractional operators possessing the desired inverse properties. More precisely, not every transition function $\mu$ gives rise to a pair of kernels $(h_\mu, k_\mu)$ satisfying the Hadamard-Sonine relation in \eqref{REP14} and consequently the Hadamard analogue of the Fundamental Theorem of Fractional Calculus.

As in the Laplace transform based theory developed by Scarpi and subsequently formalized and extended by Garrappa et al.\ \cite{Garrapa-Giusti-Mainardi}, the existence of a Sonine pair is the essential ingredient. In our setting, this requirement is expressed with respect to the Hadamard-Mellin convolution in \eqref{HMC}, rather than a Laplace convolution.

Now, let 
\[
    h_\mu ,k_\mu:[1,\infty) \to \mathbb{R}
\] 
denote the candidate integral and derivative kernels. They are required to satisfy the Hadamard-Sonine identity \eqref{REP14}, or, equivalently 
\[
    H_{\mu,1}(s)K_{\mu,1}(s)=(-s)^{-1},\quad \re s < 0,
\]
in the truncated Mellin transform domain.

Consequently, the principal problem is to determine which transition functions $\mu : [1, \infty) \to (0,1)$ produce Mellin-transformable kernels satisfying the above characterization. A complete characterization of such transition functions appears to be a difficult open problem. Therefore, as in Laplace based theory, we restrict ourselves to minimal assumptions ensuring the resulting operators are well-defined.

\subsection{Behaviour Near the Initial Value}\label{subsec:3.2}

To establish suitable conditions ensuring that the Mellin symbols $H_{\mu,1}$ and $K_{\mu,1}$ are the truncated Mellin transforms of the kernel functions $h_\mu$ and $k_\mu$, we first recall the observation made by Garrappa et al.\cite{Garrapa-Giusti-Mainardi} that if a complex-valued function $G$ is the Laplace transform of $g$ then its Laplace transform $G$ satisfies $G(s) \to 0$ as $s \to \infty$. If we additionally suppose that 
\[
    \lim_{x\to 0} g(x) = \Bar{\mu}\in (0,1)
\] 
then, by the initial-value theorem for the Laplace transform \cite{page}, $s G(s)\to \Bar{\mu}\in (0,1)$ for $s \to \infty$. This ensures that $\Phi_\mu(s) = s^{s G(s)-1} \to 0$ and $\Psi_\mu(s) = s^{-s G(s)} \to 0$ as $s \to \infty$.

We have seen in \eqref{eq:comm-diag-1} that the Laplace transform on $(0,\infty)$ is isomorphic to the truncated Mellin transform on $[1,\infty)$ under logarithmic change of variables. Thus we can deduce that if a complex-valued function $Y_1$ is the truncated Mellin transform of $y:[1,\infty) \to \mathbb C$, then 
\[
    Y_1(s) \to 0 \quad \text{ as }\quad \re s \to -\infty.
\] 
In addition, suppose the transition function \[\mu:[1,\infty) \to (0,1)\] admits a limit in $(0,1)$ as $x \to 1$, i.e. 
\[
    \lim_{x \to 1}\mu(x) = \Bar{\mu}\in (0,1)
\] 
then, 
\[
    (-s)M_1(s)\to \Bar{\mu}\in (0,1)\quad \text{ as } \quad \re s \to -\infty.
\]

Consequently, 
\[
    H_{\mu,1}(s)=(-s)^{(-s)M_1(s)-1} \to 0 
    \quad \text{ and } \quad
    K_{\mu,1}(s)=(-s)^{-(-s)M_1(s)} \to 0 
    \quad \text{ as }\quad \re s \to -\infty
\] 
so that the inverse truncated Mellin transform exists.

Hence, any integrable transition function 
\[
    \mu:[1,\infty) \to (0,1)
\] 
admitting a truncated Mellin transform $M_1$ is a natural candidate for generating a pair of variable-order Hadamard fractional operators $(\prescript{\mathrm {HC}}{}D^{\mu}_{1},\prescript{\mathrm H}{}I^{\mu}_{1})$.

\subsection{General Assumptions}\label{subsec:3.3}
The complete characterization of transition functions generating a Sonine kernel pair in the Hadamard setting is beyond the scope of the present work. Instead, we assume throughout that the order function $\mu$ is chosen so that
\begin{enumerate}
\item[$B_1$:] $\mu$ is locally integrable on $[1,\infty)$;
\item[$B_2$:] its truncated Mellin transform $M_1$ exists on $\{ z \in \mathbb C : \re z < 0 \}$;
\item[$B_3$:] $\lim_{x \to 1}\mu(x) = \Bar{\mu} \in (0,1)$ holds;
\item[$B_4$:] the associated Mellin symbols $K_{\mu,1}$ and $H_{\mu,1}$ admit inverses.
\end{enumerate}

Under these assumptions the corresponding variable-order Hadamard fractional integral and derivative satisfy the fundamental theorem of Hadamard fractional calculus and provide a consistent Mellin-type analogue of Scarpi's variable-order fractional operators.

\section{Examples of Physically Relevant Transitions Functions}
\label{sec:examples}

In this section, we introduce several examples of functions $\mu$ suitable for the construction of variable-order Hadamard fractional operators $\prescript{\mathrm {HC}}{}D^{\mu}_{1}$ and $\prescript{\mathrm H}{}I^{\mu}_{1}$. We restrict our attention to physically meaningful transition functions for which the fractional order changes monotonically from an initial value $\mu_1$ near $x=1$ to a limiting value $\mu_2$ as $x \to \infty.$ Such functions model processes whose memory characteristics evolve gradually on a logarithmic scale. Inspired by the variable-order framework introduced in \cite{Garrapa-Giusti-Mainardi} for Scarpi-type fractional operators, we associate with each admissible transition function $\mu$ a pair of Hadamard-Mellin kernels $k_\mu$ and $h_\mu$ which define the corresponding variable-order Hadamard fractional integral and derivative. These kernels are assumed to satisfy the Hadamard-Sonine condition under the Mellin convention, ensuring the validity of the fundamental theorem of the associated fractional calculus.

In general, explicit expressions for the Hadamard-Mellin kernels are not available, even when both the transition function and its transform admit simple analytic forms. Consequently, the kernels must typically be obtained through numerical inversion of the corresponding Mellin symbols. This is analogous to the situation encountered in Scarpi's variable-order fractional calculus \cite{Garrapa-Giusti-Mainardi}, where the kernel functions are likewise recovered by numerical inversion of Laplace transform-domain representations. Since the focus of the present work is the analytical formulation of the variable-order Hadamard framework, the numerical inversion procedures are not discussed here.

These example order functions---whose selection is inspired by the corresponding suggestions for the Riemann-Liouville case in \cite{Garrapa-Giusti-Mainardi}---will be used in Section \ref{sec:ode} where we discuss associated variable-order differential equations.

\subsection{Example 1: Power-Law Transition Function}
\label{subsec:4.1}

Our first example is the variable-order function 
\begin{equation}
    \label{ex1}
    \mu(x)=\mu_2+(\mu_1-\mu_2)x^{-c},  \quad x\in[1,\infty),
\end{equation}
for 
\[
    0<\mu_1<\mu_2<1,
\] 
where $c>0$ is the transition rate.
Clearly, $\mu(1) = \mu_1$ and $\lim_{x \to \infty}\mu(x)=\mu_2$. 

We see that under the logarithmic change of variable $t=\log x$ as suggested by the statement of Theorem \ref{thm:hc-c-var}, the order function \eqref{ex1} corresponds to the exponential transition function for the variable-order Caputo derivative introduced in \cite[Section 4.1]{Garrapa-Giusti-Mainardi} which was studied extensively in \cite{Garrapa-Giusti, Giusti-Garrapa}.

Now, computing the truncated Mellin transform of \eqref{ex1}, we have 
\begin{equation}
    \label{ex1m}
    M_1(s) = \int_1^{\infty}x^{s-1}\mu(x)dx
    = -\frac{\mu_1s-\mu_2c}{s(s-c)},\quad \re s <0.
\end{equation}
Hence, 
\[
    H_{\mu,1}(s) = (-s)^{\left((\mu_1-1)s-(\mu_2-1)c\right) / (s-c)}
    \quad \text{and } \quad 
    K_{\mu,1}(s)=(-s)^{-(\mu_1 s-\mu_2 c)/(s-c)}
\]
which coincides with the results obtained by applying eq.~\eqref{eq:H-Phi} to the representation of $\Phi_\alpha$ given in \cite[Section 4.1]{Garrapa-Giusti-Mainardi}.

\subsection{Example 2: Distributed order Power-Law Transition Function} 
\label{subsec:4.2}

As a second example, we consider the transition function

\begin{equation}
    \label{ex2}
    \mu(x)=\mu_2+(\mu_1-\mu_2)\int_0^1 x^{-cz}dz,  \quad x\in[1,\infty),
\end{equation}
for $0<\mu_1<\mu_2<1$ where $c>0$ is the transition rate.

Since $\lim_{x \to \infty}\int_0^1 x^{-cz}dz = \int_0^1\lim_{x \to \infty}\frac{1}{x^{cz}}dz=0$, it is obvious that $\mu(1)=\mu_1$ and $\lim_{x \to \infty}\mu(x)=\mu_2$. Moreover,
\[
    M_1(s) = \int_1^{\infty}x^{s-1}\mu(x)dx = -\frac{\mu_2}{s}+\frac{\mu_1-\mu_2}{c}\log(1-\frac{c}{s}), \quad  \re{s} <0.
\]
Hence,
\[
    H_{\mu,1}(s) = (-s)^{\mu_2-(\mu_1-\mu_2)\log \left((1-\frac{c}{s})^{s/c}\right)-1} 
    \quad \text{and } \quad 
    K_{\mu,1}(s) = (-s)^{-\mu_2+(\mu_1-\mu_2)\log\left((1-\frac{c}{s})^{s/c}\right)}.
\]

\subsection{Example 3: Distributed Order Logarithmic Power Transition Function}
\label{subsec:4.3}

When we choose
\begin{equation}
    \label{ex3}
    \mu(x) = \mu_2+(\mu_1-\mu_2)\int_0^1\frac{\log^{\lambda}(x)}{x^c\Gamma(\lambda+1)}d\lambda,  \quad x\in[1,\infty),
\end{equation}
for $0<\mu_1<\mu_2<1$, where $c>0$ is the transition rate, it is once again obvious that $\mu(1)=\mu_1$, and using the L'Hospital rule, $\lim_{x\to \infty}\frac{\log^{\lambda}x}{x^c}=0$, $\lambda\in(0,1)$, $c>0$, i.e.\ $\lim_{x\to \infty}\mu(x)=\mu_2$.
By the substitution $\log(x)=t$, we have
\[
    \int_1^{\infty}x^{s-c-1}(\log^{\lambda}x)dx
    = \int_0^{\infty}t^{\lambda} \mathrm e^{-(c-s)t} dt
    = \frac{\Gamma(\lambda+1)}{(c-s)^{\lambda+1}}, \quad \re s<0.
\]
Hence, 
\[
    \int_1^{\infty}x^{s-1}\int_0^1\frac{\log^{\lambda}(x)}{x^c\Gamma(\lambda+1)} d\lambda \, dx
    = \int_0^1\frac{1}{\Gamma(\lambda+1)}\int_1^{\infty}x^{s-c-1}\log^{\lambda}(x) dx \, d\lambda 
    = \frac{1}{(c-s)^{\lambda+1}}, \quad \re s<0,
\]
i.e.
\[
    M_1(s) = \int_1^{\infty}x^{s-1}\mu(x)dx
    = -\frac{\mu_2}{s}+\frac{\mu_1-\mu_2}{(c-s)^{\lambda+1}}, \quad  \re{s} <0. 
\]
Consequently,
\[
    H_{\mu,1}(s) = (-s)^{\mu_2-(\mu_1-\mu_2)s(c-s)^{-\lambda-1}-1}
    \quad \text{and } \quad 
    K_{\mu,1}(s) = (-s)^{-\mu_2+(\mu_1-\mu_2)s(c-s)^{-\lambda-1}}.
\]

\subsection{Example 4: Logarithmic Order Transition of Mittag-Leffler Function Type}
\label{subsec:4.4}

The power-law (exponential-logarithmic) transition function of Subsection \ref{subsec:4.1} can be generalized by utilizing the one-parameter Mittag-Leffler function evaluated on a logarithmic scale as discussed in \cite[Section 4.2]{Garrapa-Giusti-Mainardi} for the Caputo setting. Specifically, let 
\begin{equation}
    \label{ex4}\mu(x)=\mu_2+(\mu_1-\mu_2)E_{\alpha}(-c(\log{x})^\alpha),  \quad x\in[1,\infty),
\end{equation}
where $c>0$, $\alpha>0$ and 
\[
    E_{\alpha}(z) = \sum_{k-0}^{\infty}\frac{z^k}{\Gamma(\alpha k +1)}
\] 
is the classical one-parameter Mittag-Leffler function studied in \cite{Gornflo-Kilbas-Minardi}.

The additional parameter $\alpha$ provides greater flexibility in controlling the transition from the initial order $\mu_1$ to the limiting order $\mu_2$. Indeed, $\mu(1) = \mu_1$ since $E_1(0)=1$, and using the large-$z$ asymptotic expansion, $E_\alpha(-z) \to 0$ as $z \to \infty$, so $\lim_{x\to \infty} \mu(x) = \mu_2$. Furthermore, when $\alpha=1$, $E_{1}(-c(\log{x}))=x^{-c}$, and the exponential-logarithmic transition function \eqref{ex1} is recovered as a particular case.

So, applying the truncated Mellin transform to the variable-order function in \eqref{ex4} yields the algebraic representation 
\[
    M_1(s) = \int_{1}^\infty x^{s-1}\mu(x)dx 
    = \frac{\mu_{2}c+\mu_{1}(-s)^\alpha}{-s(c+(-s)^\alpha)},
    \quad \re s<0.
\] 
Hence, 
\[
    H_{\mu,1}(s) = (-s)^{\left((\mu_2-1)c+(\mu_1-1)(-s)^\alpha\right) / \left(c+(-s)^\alpha\right)}
    \quad \text{and } \quad 
    K_{\mu,1}(s)=(-s)^{-\left(\mu_2 c+\mu_1(-s)^\alpha\right)/\left(c+(-s)^\alpha\right)}.
\]
Once again, this could also be derived by applying eq.~\eqref{eq:H-Phi} to the representation of $\Phi_\alpha$ given in \cite[Section 4.2]{Garrapa-Giusti-Mainardi}.

\subsection{Example 5: Logarithmic Order Transition of Error Function Type}\label{subsec:4.5}

Let once again $0<\mu_1<\mu_2<1$ and $c>0$. Our last example is the logarithmic variable-order function 
\begin{equation}
    \label{ex5}
    \mu(x) = \mu_2+(\mu_1-\mu_2) \erf(\sqrt{c\log{x}}),\quad x\ge 1,
\end{equation}
where 
\[
    \erf(y)=\frac{2}{\sqrt{\pi}}\int_{0}^y e^{-t^2}dt
\] 
denotes the Gaussian error function. This can be interpreted as having been obtained by applying Theorem \ref{thm:hc-c-var} to the example for the variable-order Caputo derivative discussed in \cite[Section 4.3]{Garrapa-Giusti-Mainardi}.

This function provides a smooth monotone transition of the order function $\mu(x)$, from the initial value $\mu_1$ at $x=1$ to its asymptotic state $\mu_2$ as $x \to \infty$. 
Indeed, $\mu(1)=\mu_1$ and $\lim_{x\to \infty}\mu(x)=\mu_2$ since $\erf(0)=0$ and $\lim_{x\to \infty} \erf(x) = 1$.

This order function can be structurally framed as a particular generalization of the Log-Mittag-Leffler transition. It expands clearly into a $3$-parameter Mittag-Leffler (Prabhakar) function scaled by a logarithmic power:
\[
    \erf(\sqrt{c\log{x}}) = (\sqrt{c\log{x}}) E_{1,3/2}^{1/2}(-c\log{x})
\] 
where $E_{\alpha,\beta}^\gamma$ denotes the Prabhakar function (see, e.g.,\cite{Giusti-Colo-Garra, Garrappa, Gornflo-Kilbas-Minardi, Prabhakar}). 
Thus, the truncated Mellin transform of $\mu$ is 
\[
    M_1(s) = \int_{1}^\infty x^{s-1}\mu(x)dx 
    = \frac{\mu_{2}\sqrt{c}+\mu_{1}(\sqrt{-s+c}-\sqrt{c})}{-s\sqrt{-s+c}},
    \quad \re s <0.
\] 
Hence, 
\[
    H_{\mu,1}(s) = (-s)^{\left(\mu_{2}\sqrt{c}+\mu_{1}(\sqrt{-s+c}-\sqrt{c})-\sqrt{-s+c}\right) / \sqrt{-s+c}}
    \quad \text{and} \quad 
    K_{\mu,1}(s) = (-s)^{-\left(\mu_{2}\sqrt{c}+\mu_{1}(\sqrt{-s+c}-\sqrt{c})\right) / \sqrt{-s+c}}.
\]

\section{Hadamard Fractional Relaxation Equation}\label{sec5}
\label{sec:ode}

This section is devoted to a preliminary study of the variable-order Hadamard fractional relaxation equation 
\begin{equation}
    \label{eq19}
    \prescript{\mathrm{HC}}{}D^{\mu}_{1}y(x) = -\lambda y(x), \quad y(1)=y_{0},
\end{equation}
where $\prescript{\mathrm{HC}}{}D^{\mu}_{1}$ denotes the variable-order Caputo-Hadamard fractional derivative in \eqref{eq12}, $\lambda>0$ is a real relaxation parameter, and the order function satisfies $0<\mu(x)<1$ for $x\ge 1$.

\subsection{Analytical Consiiderations \label{subsec:5.1}}
Unlike to the fixed order case, obtaining closed form analytical solutions of the above initial value problem is generally not possible. The principal difficulty arises from the fact that the associated Hadamard-Sonine kernels $k_\mu$ and $h_\mu$ do not admit explicit expressions for arbitrary variable-order functions $\mu$. Consequently, the analysis naturally relies on an operational representation in Mellin space and on a numerical inversion of the truncated Mellin transform.

In this spirit, applying the truncated Mellin transform to the relaxation equation \eqref{eq19} and using the operational formula established in \eqref{REP13} for the variable-order Caputo-Hadamard derivative, one obtains 
\[
    (-s)^{(-s)M_1(s)}Y_1(s)-(-s)^{(-s)M_1(s)-1}y_0 = -\lambda Y_1(s)
\] 
where $Y_1$ denotes the truncated Mellin transform of the unknown solution $y$.
After straightforward algebraic manipulations, this yields 
\begin{align}
\label{eq:sol-ode1}
Y_1(s) & = \frac{y_0}{(-s)\left(1+\lambda K_{\mu,1}(s)\right)} \nonumber\\
    & = -\frac{y_0}{s}\sum_{n=0}^{\infty}\left(-\lambda(-s)^{sM_1(s)}\right)^n, \qquad \left|\lambda(-s)^{sM_1(s)}\right| < 1.
\end{align} 
Hence, by Proposition \ref{prop:inv-mellin}, the solution in the physical domain is formally recovered through the inverse truncated Mellin transform in the form
\begin{equation}
    \label{eq:formal-solution}
    y(x) = \frac{y_0}{2\pi i}\sum_{n=0}^{\infty}(-\lambda)^n \int_{\sigma-i\infty}^{\sigma+i\infty} x^{-s} (-s)^{sM_1(s)n-1}ds,
\end{equation}
which in general must be evaluated numerically by applying one of the numerical inversion techniques optimized for the truncated Mellin transform type integral.

\subsection{Numerical illustrations \label{subsec:5.2}}
However, for the variable-order transition functions $\mu$ introduced in Section \ref{sec:examples}, we may also exploit eq.~\eqref{eq:sol-ode1} in connection with the observations from the commutative diagram \eqref{eq:comm-diag-1}. In other words, we compute $Y_1$ from eq.~\eqref{eq:sol-ode1} (which is possible because, as seen in Section \ref{sec:examples}, the function $K_{\mu,1}$ is known in all cases that we consider) and then apply the inverse Laplace transform to the function $\bar Y_1$ with $\bar Y_1(s) = Y_1(-s)$ to obtain the solution $y$ of the initial value problem. For this step, many implementations of efficient numerical algorithms are available; our approach uses the Stehfest method \cite{Stehfest} implemented in the \texttt{invertlaplace} function of Python's \texttt{mpmath} module \cite{mpmath}. This method has proven to be particularly suitable for the functions that we deal with. The results are shown in the following plots where the variable-order solution $y$ is presented alongside the solutions $y_1$ and $y_2$ obtained from the standard constant-order Hadamard derivatives of orders $\mu_1$ and $\mu_2$, respectively, allowing for direct comparison between variable- and constant-order dynamics.
In all cases, each plot contains curves for $\lambda = 0.2$ (red), $\lambda = 1$ (blue) and $\lambda = 4$ (black). The solutions for the associated variable-order problems are plotted with continuous lines, the solutions for the constant order $\mu = 0.6$ are dashed, and the solutions for the constant case $\mu = 0.8$ are dotted.


\begin{figure}[hbt]
    \centering
    \includegraphics[width=0.7\textwidth]{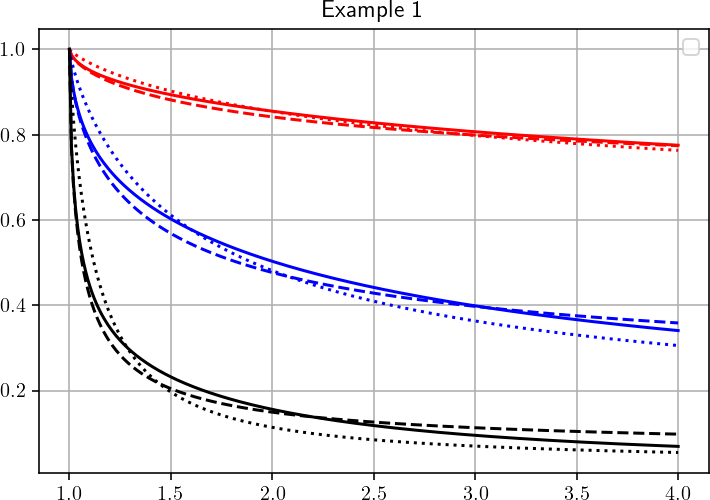}
    \caption{\label{fig:ex1}Solutions $y$ to the relaxation equation \eqref{eq19} for various values of $\lambda$ with $y_0 = 1$ and $\mu$ chosen as in eq.~\eqref{ex1} with $\mu_1=0.6$, $\mu_2=0.8$ and $c=2.0$ (continuous lines), constant order $\mu = 0.6$ (dashed) and constant $\mu = 0.8$ (dotted). The red curves show the solutions for curves for $\lambda = 0.2$, blue relates to $\lambda = 1$, and black to $\lambda = 4$.}
\end{figure}

In all examples, we notice that the dashed graphs, relating to $\mu(x) = 0.6$, decay very fast in a short initial interval near the starting point $x=1$, whereas the dotted graphs ($\mu(x) = 0.8$) decay slower there. For larger values of $x$, this is then reversed, and asymptotically for $x \to \infty$ the dashed curves for $\mu(x) = 0.6)$ decay slower than the dotted ones for $\mu(x) = 0.8$. This behaviour is perfectly in line with the expectations for a fractional relaxation equation with constant differentiation order. 

Moreover, we can see that the continuous lines representing the solutions in the non-constant order case approach the dotted lines as $x$ becomes large. This also matches the expectations because, for increasing $x$, the order $\mu(x)$ approaches $\mu_2 = 0.8$.

Furthermore, we consistently observe that the red curves ($\lambda = 0.2$) are always at the top, the blue curves ($\lambda = 1$) in the middle and the black curves ($\lambda = 4$) at the bottom, which indicates the significance of the coefficient $\lambda$ on the right-hand side of the differential equation \eqref{eq19} for the decay behaviour: Large values of $\lambda$ imply a faster decay of the solutions $y(x)$ as $x$ increases. Once again, this confirms what one would have expected for a relaxation equation.

\begin{figure}[hbp]
    \centering
    \includegraphics[width=0.7\textwidth]{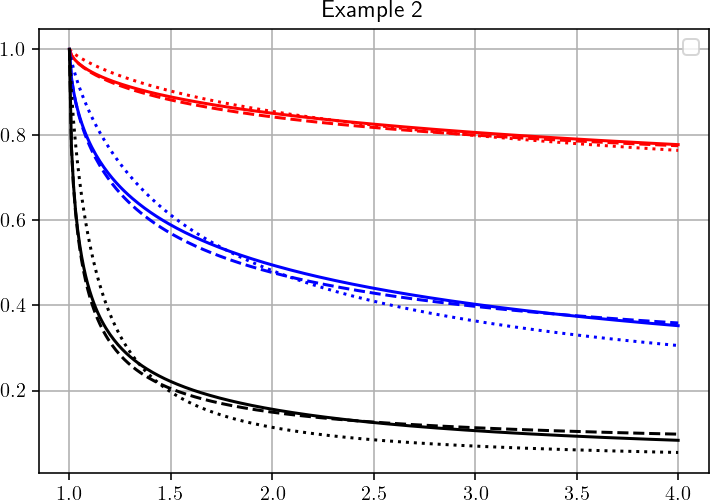}
    \caption{\label{fig:ex2}Solutions $y$ to the relaxation equation \eqref{eq19} for various values of $\lambda$ with $y_0 = 1$ and $\mu$ chosen as in eq.~\eqref{ex2} with $\mu_1=0.6$, $\mu_2=0.8$ and $c=2.0$ (continuous lines), constant order $\mu = 0.6$ (dashed) and constant $\mu = 0.8$ (dotted). The red curves show the solutions for curves for $\lambda = 0.2$, blue relates to $\lambda = 1$, and black to $\lambda = 4$.}
\end{figure}

\begin{figure}
    \centering
    \includegraphics[width=0.7\textwidth]{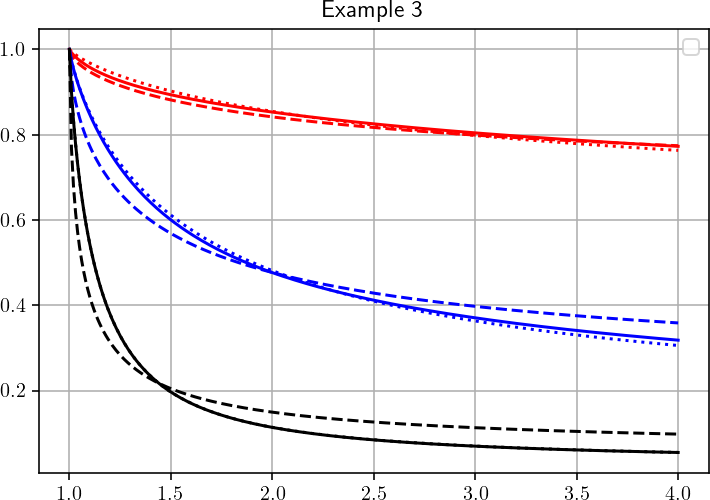}
    \caption{\label{fig:ex3}Solutions $y$ to the relaxation equation \eqref{eq19} for various values of $\lambda$ with $y_0 = 1$ and $\mu$ chosen as in eq.~\eqref{ex3} with $\mu_1=0.6$, $\mu_2=0.8$ and $c=2.0$ (continuous lines), constant order $\mu = 0.6$ (dashed) and constant $\mu = 0.8$ (dotted). The red curves show the solutions for curves for $\lambda = 0.2$, blue relates to $\lambda = 1$, and black to $\lambda = 4$.}
\end{figure}

\begin{figure}
    \centering
    \includegraphics[width=0.49\textwidth]{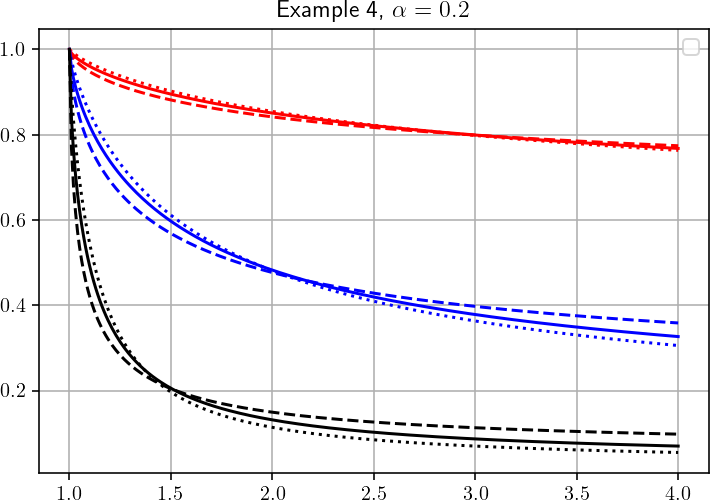} \hfill 
    \includegraphics[width=0.49\textwidth]{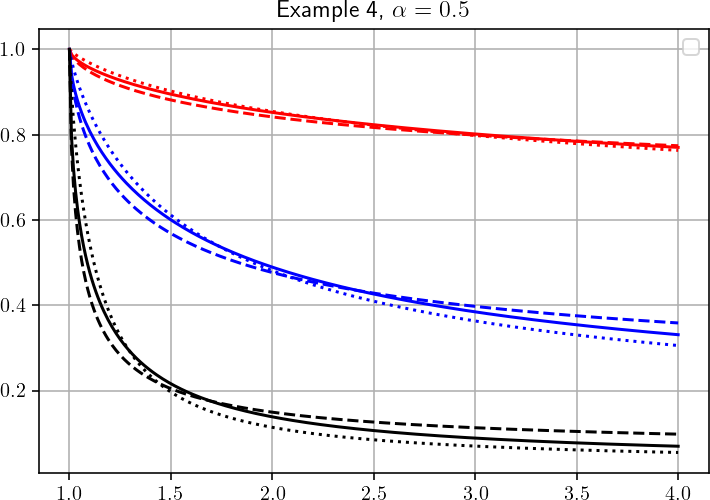} 
    \includegraphics[width=0.49\textwidth]{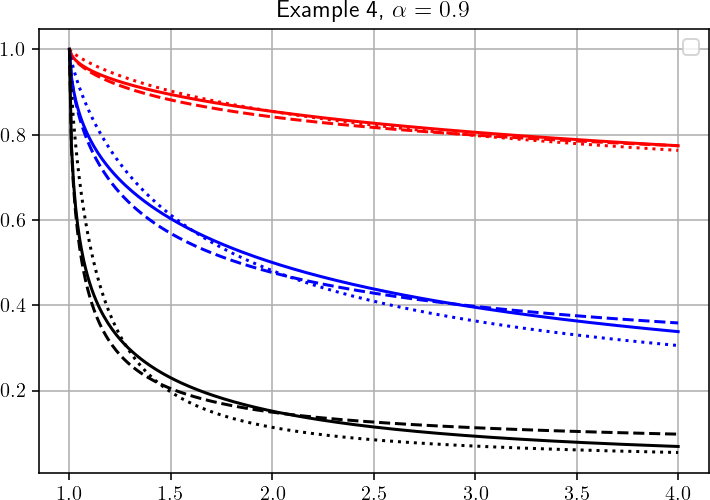} \hfill 
    \includegraphics[width=0.49\textwidth]{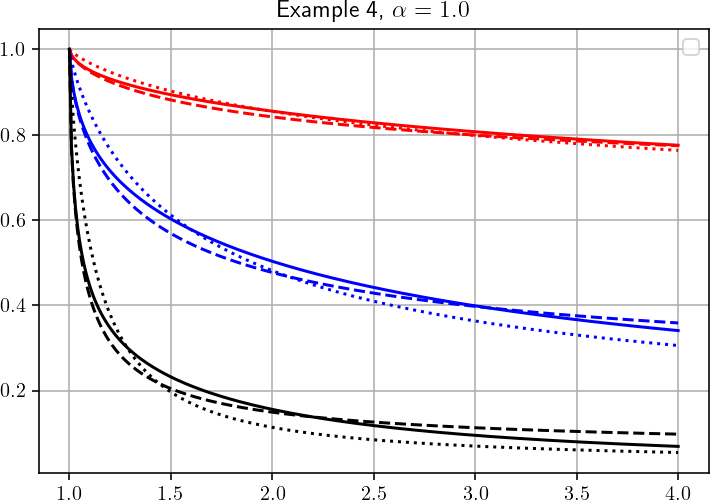} 
    \caption{\label{fig:ex4}Solutions $y$ to the relaxation equation \eqref{eq19} for various values of $\lambda$ with $y_0 = 1$ and $\mu$ chosen as in eq.~\eqref{ex4} with $\mu_1=0.6$, $\mu_2=0.8$ and $c=2.0$ (continuous lines), constant order $\mu = 0.6$ (dashed) and constant $\mu = 0.8$ (dotted). The red curves show the solutions for curves for $\lambda = 0.2$, blue relates to $\lambda = 1$, and black to $\lambda = 4$. The results are plotted for $\alpha = 0.2$ (top left), $\alpha = 0.5$ (top right), $\alpha = 0.9$ (bottom left) and $\alpha = 1$ (bottom right).}
\end{figure}

\begin{figure}
    \centering
    \includegraphics[width=0.7\textwidth]{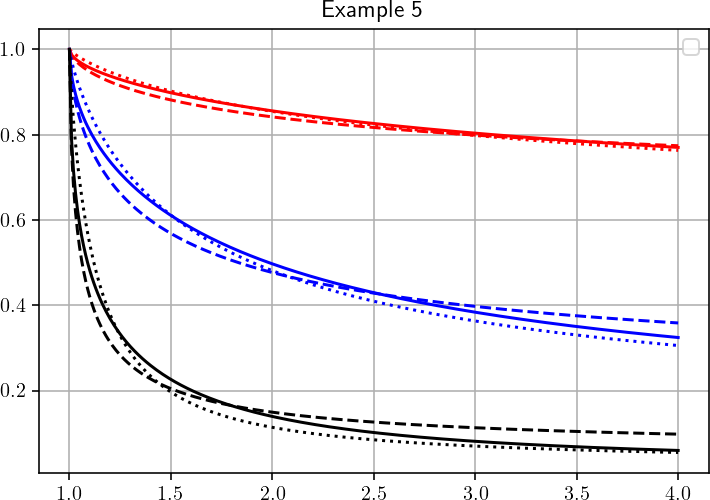}
    \caption{\label{fig:ex5}Solutions $y$ to the relaxation equation \eqref{eq19} for various values of $\lambda$ with $y_0 = 1$ and $\mu$ chosen as in eq.~\eqref{ex5} with $\mu_1=0.6$, $\mu_2=0.8$ and $c=2.0$ (continuous lines), constant order $\mu = 0.6$ (dashed) and constant $\mu = 0.8$ (dotted). The red curves show the solutions for curves for $\lambda = 0.2$, blue relates to $\lambda = 1$, and black to $\lambda = 4$.}
\end{figure}

\begin{figure}[hbt]
    \includegraphics[width=0.45\textwidth]{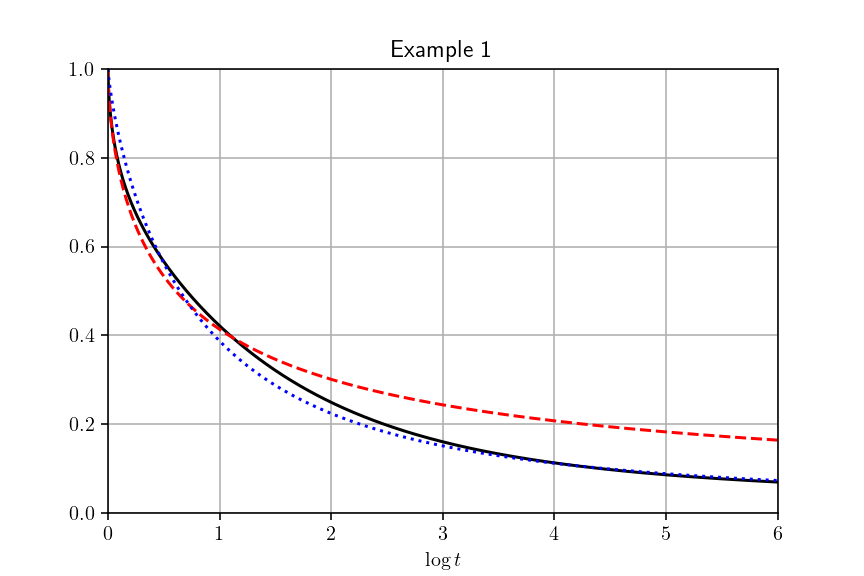}
    \hfill
    \includegraphics[width=0.45\textwidth]{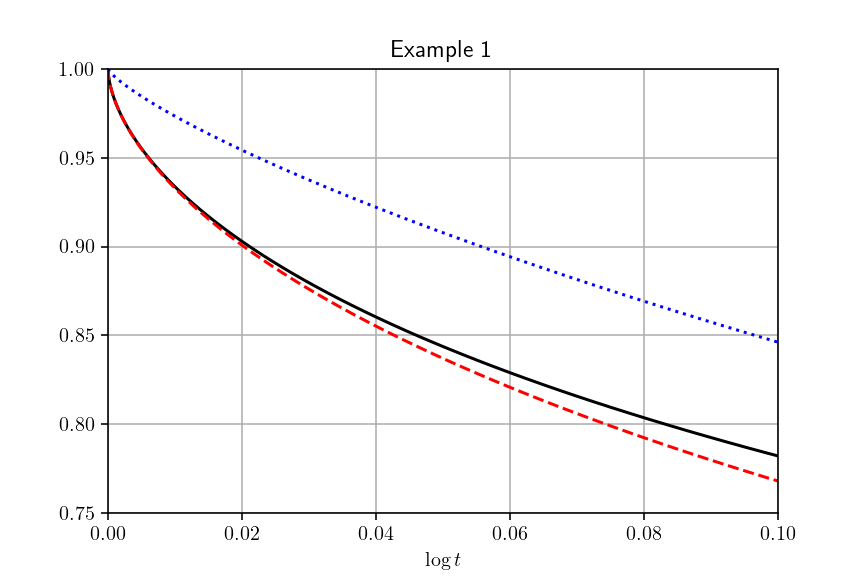}
    \caption{\label{fig:hc-c}Solutions $y$ to the relaxation equation \eqref{eq19} for $\lambda = 1$ with $y_0 = 1$ and $\mu$ chosen as in eq.~\eqref{ex1} with $\mu_1=0.6$, $\mu_2=0.8$ and $c=2.0$ (continuous line, black), constant order $\mu = 0.6$ (dashed, red) and constant $\mu = 0.8$ (dotted, blue). In this plot, the line styles and colors are chosen in the same way as in \cite[Fig.\ 11]{Garrapa-Giusti-Mainardi}. The left panel shows the solutions over the complete interval under consideration, $\log t \in [0, 6]$, i.e.\ $t \in [1, \exp(6)$, and the right panel gives a magnified view of the behaviour of th solutions near the initial point.}
\end{figure}

To conclude this part of the discussion, we provide in Fig.\ \ref{fig:hc-c} another plot that illustrates our findings from Subsection \ref{subs:hc-c}. Here we have once again computed the solutions to the variable-order relaxation equation \eqref{eq19} with the order function $\mu$ from eq.\ \eqref{ex1} that we had already shown in Fig.\ \ref{fig:ex1}. The difference to that earlier figure is that we have now computed the solutions $y$ over the interval $[1, \exp(6)]$ and that we have plotted $y(t)$ vs.\ $\log t$ rather than vs.\ $t$ itself. According to our results from Subsection \ref{subs:hc-c}, the resulting graphs should have exactly the same visual appearance as those presented by Garrappa et al.\ \cite{Garrapa-Giusti-Mainardi} in their corresponding analysis for the variable-order Caputo problem. A comparison of our graphs with those of \cite[Fig.\ 11]{Garrapa-Giusti-Mainardi} shows that this is indeed the case. Analog observations can be made for the other examples of order functions.

\section{Higher-order Hadamard Fractional Operators}\label{sec6}

So far, our analysis has been restricted to variable-order Hadamard fractional integrals and derivatives with orders satisfying $0<\mu(x)<1$.

To extend the theory to higher-order operators, where the variable order takes values in the interval $n-1 < \mu(x) < n$ with some $n \in \mathbb{N}$, $n\ge 1$, additional considerations are required to preserve the fundamental inverse relationship between the corresponding fractional integral and derivative operators. To do this, we shall explore some preliminary ideas similar to those used in \cite[Section 6]{Garrapa-Giusti-Mainardi}.

As a prototype problem, we consider the power-law transition function over the scaling domain 
\[
    \mu(x) = \mu_2 + (\mu_1 - \mu_2) x^{-c},\quad c>0,\quad x\ge 1
\] 
that we had already encountered in eq.~\eqref{ex1} but where we now assume 
\[
    n-1 < \mu_1 < \mu_2 < n.
\]
The truncated Mellin transform of the variable-order function is formally the same as in eq.~\eqref{ex1m}, viz.
\[
    M_1(s) = -\frac{\mu_2}{s} - \frac{\mu_1-\mu_2}{s-c} = - \frac{\mu_1 s - \mu_2 c}{s (s-c)},
    \quad \re s <0.
\]

Unlike in the case $0 < \mu(x) < 1$, the Mellin symbol associated with higher-order Hadamard derivatives cannot be constructed directly from the first order formulation. Indeed, the corresponding Mellin symbol must satisfy suitable asymptotic conditions in order to guarantee the existence of the inverse truncated Mellin transforms defining the associated Hadamard-Sonine kernels.
Consequently, it is necessary to introduce a family of higher-order Hadamard kernel functions $h_{\mu,n}$ which satisfy the generalized Hadamard-Sonine condition \cite[Eq.~(35)]{Luchko-2} (see also \cite[Section 6]{Garrapa-Giusti-Mainardi} for the Scarpi counterpart)
\begin{equation}
    \label{eq20}
    (h_{\mu,n} \star_{\mathcal M_1} k_{\mu})(x) = \frac{(\log{x})^{n-1}}{\Gamma (n)},\quad x>1,
\end{equation}
where $\star_{\mathcal M_1}$ denotes the Hadamard-Mellin convolution. Taking the truncated Mellin transform of \eqref{eq20} yields the algebraic identity 
\[
    H_{\mu,n,1}(s) K_{\mu,1}(s) = (-s)^{-n}
\] 
or equivalently 
\[
    H_{\mu,n,1}(s) = \frac{1}{(-s)^n K_{\mu,1}(s)}.
\] 
This expression naturally generalizes the relation 
\[
    H_{\mu,1}(s)K_{\mu,1}(s) = (-s)^{-1}
\] 
established for the first-order case. The higher-order kernel is then recovered through the inverse truncated Mellin transform, 
\[ 
    h_{\mu,n}(x) = \mathcal M_1^{-1}[H_{\mu,n,1}](x)
    \quad \text{ with } \quad
    H_{\mu,n,1}(s)=(-s)^{(-s) M_1(s) - n},
\] 
where one can directly see that the necessary asymptotic condition $H_{\mu,n,1}(s) \to 0$ as $\re s \to -\infty$ is satisfied.

Accordingly, the variable-order Caputo-Hadamard fractional derivative of order $n-1<\mu(x)<n$ is defined as 
\begin{equation}
    \label{eq21}
    \prescript{\mathrm{HC}}{}D^{\mu}_{1}f(x)
    = \Theta^n\int_{1}^x h_{\mu,n}\left(\frac{x}{t}\right)f(t)\frac{dt}{t}
        -\sum_{m=0}^{n-1} (\Theta^m f)(1)h_{\mu,m}(x), \quad x>1,
\end{equation}
where $\Theta^n =\left(x\frac{d}{dx}\right)^n$ is the $n$-th order logarithmic differential operator and the functions $h_{\mu,m}$ are determined recursively from the higher-order Hadamard kernel 
\[
    h_{\mu,m}(x)
    = \Theta^n\int_{1}^x \left(\frac{x}{t}\right)\frac{(\log{t})^m}{m!}\frac{dt}{t}
    =\Theta^{n-m-1}h_{\mu,n}(x), 
    \quad m=0,1,2,\ldots,n-1.
\]
A convenient characterization of this auxiliary kernel is obtained in Mellin space as
\[
    H_{\mu,m,1}(s) = (-s)^{n-m-1}H_{\mu,n,1}(s),  \quad m-0,1,2,\ldots,n-1,
\] 
and therefore 
\[
    h_{\mu,m}(x) = \mathcal M_1^{-1}[(-\cdot)^{n-m-1}H_{\mu,n}(\cdot)](x).
\]

Suppose the function $f$ possesses sufficient logarithmic regularity, namely $\Theta^{n-1}f \in AC_{\Theta} [1,X]$, 
then using the procedure in Proposition~\ref{pro} recursively, we see that the variable-order Caputo-Hadamard derivative \eqref{eq21} admits a simpler convolution representation 
\[
    \prescript{\mathrm{HC}}{}D^{\mu(x)}_{1}f(x)
    =\int_{1}^x h_{\mu,n}\left(\frac{x}{t}\right) \Theta ^n f(t) \frac{dt}{t}
\] 
which is the direct Hadamard analogue of the higher-order Scarpi derivative developed in \cite[Section 6]{Garrapa-Giusti-Mainardi}.

Finally, observe that setting $n=1$ immediately recovers the variable-order Hadamard operators developed in the previous sections. Hence, this construction provides a natural extension of the theory from orders $0 < \mu(x) < 1$ to arbitrary variable orders satisfying $n-1<\mu(x)<n$, $n\in\mathbb{N}$, while preserving the generalized Hadamard-Sonine structure and the operational framework based on the truncated Mellin transform.

\section{Conclusion}\label{sec7}

This paper aims at making a further steps towards expanding Scarpi's concept of variable-order fractional calculus into logarithmic and scale-invariant domains. While previous work by Garrappa et al. \cite{Garrapa-Giusti-Mainardi} successfully revived Scarpi's ideas within the theory of generalized fractional calculus for Riemann-Liouville and Caputo operators, those constructions were structurally restricted to translation-invariant scales on $[0,\infty)$ via the Laplace transform. In this work, we have developed the exact Mellin-based analogue for Hadamard fractional operators. By employing the truncated Mellin transform on $[1,\infty)$, we have framed variable-order Hadamard calculus within the modern generalized fractional framework and provided the operational tools required to evaluate these operators and solve their associated initial-value problems.

Just as in the Laplace-based theory developed in \cite{Garrapa-Giusti-Mainardi}, several fundamental problems remain open in this setting, including the complete characterization of logarithmic transition function, the analytical properties of differential equations associated with the resulting variable-order operators, and the development of the efficient numerical methods for more general problems. A particularly important direction for further research is the the development of a general methodology based on fractional calculus with respect to a function. Such a framework could unify the Laplace-transform approach of \cite{Garrapa-Giusti-Mainardi} and the Mellin-transform approach developed here by treating them as particular cases associated with different underlying transformation structures. This could provide a broader and systematic framework for the construction and analysis of variable-order fractional operators beyond the classical Riemann-Liouville, Caputo, and Hadamard settings.

\section*{Acknowledgements}
Part of the work described in this paper was performed while Ibrahim A. Saleh visited the Institute of Digital Engineering at the Technical University of Applied Sciences Würzburg-Schweinfurt. Ibrahim A. Saleh was supported by the SGS2026 project of the Department of Mathematics, University of Ostrava, Czech Republic.

\end{document}